\documentclass[11pt]{amsart}
\usepackage[a4paper,margin=26mm]{geometry}
\usepackage[T1]{fontenc}
\usepackage{lmodern}
\usepackage{amsmath,amssymb,amsthm,mathtools}
\usepackage{microtype}
\usepackage[hidelinks]{hyperref}

\newtheorem{theorem}{Theorem}
\newtheorem{lemma}[theorem]{Lemma}
\newcommand{\ph}{\varphi}
\newcommand{\li}{\operatorname{li}}
\newcommand{\one}{\mathbf{1}}

\title[Moments of the shifted prime-divisor function]
{Conditional asymptotic formulae for the moments of the shifted prime-divisor function}

\author[Y. Ding]{Yuchen Ding}
\address[Yuchen Ding]{School of Mathematics, Yangzhou University,
Yangzhou 225002, People's Republic of China}
\address{HUN-REN Alfr\'ed R\'enyi Institute of Mathematics,
Budapest, Pf.~127, H-1364 Hungary}
\email{ycding@yzu.edu.cn}

\author[S. Fan]{Steve Fan}
\address[Steve Fan]{Department of Mathematics, University of Georgia,
Athens, GA 30602, USA}
\email{steve.fan@uga.edu}


\begin{document}

\begin{abstract}
Let $\omega^*(n)$ count the primes $p$ for which $p-1$ divides $n$.
Fan and Pomerance conjectured that for every fixed integer $k\ge2$,
there is a constant $C_k>0$ such that
\[
  \sum_{n\le x}\omega^*(n)^k\sim C_kx(\log x)^{2^k-k-1}.
\]
We establish this asymptotic for every fixed $k\ge2$ under the Elliott--Halberstam conjecture.
The constant $C_k$ can be expressed as the
product of a convergent Euler product and an explicit $k$-dimensional
integral. In particular, we have $C_2=\zeta(2)^2\zeta(3)/\zeta(6)$,
confirming the constant proposed by Fan in the conjecture of
M.~R.~Murty and V.~K.~Murty. For $k=3$, we obtain a closed form
for the integral involving $\zeta(2)$, $\zeta(3)$ and $\log 2$.
Along the way, we also obtain, for each
$k\ge2$, the corresponding asymptotic formula for the number of ordered
prime tuples $(p_1,\ldots,p_k)$ satisfying $[p_1-1,\ldots,p_k-1]\le x$.
\end{abstract}

\maketitle

\section{Introduction}

For a positive integer $n$, let
\[
  \omega^*(n):=\sum_{p-1\mid n}1,
\]
where $p$ runs over primes. For each positive integer $k$, define
the $k$-th moment of $\omega^*$ by
\[
  M_k(x):=\frac1x\sum_{n\le x}\omega^*(n)^k.
\]
The study of these moments goes back to Prachar \cite{Prachar},
who proved in 1955 that
\[
  M_1(x)=\log\log x+B+O\left(\frac1{\log x}\right)
\]
for some constant $B$, and that $M_2(x)\ll(\log x)^2$.
The first moment therefore resembles the mean
value of the usual prime-divisor function $\omega(n)$, but the higher
moments have a different order of magnitude.

In a letter to Prachar, Erd\H{o}s \cite{Erdos} proved that the number
of prime pairs satisfying $[p-1,q-1]\le x$ is
$O\bigl(x(\log\log x)^3\bigr)$, and a note added in proof outlined the
sharper bound $O(x)$. Here and below, square brackets denote the least
common multiple. Murty and Murty \cite{MM} supplied a complete proof of
the linear bound and showed that
\[
  (\log\log x)^3\ll M_2(x)\ll\log x.
\]
They also conjectured that there is some constant $C_2>0$ such that
\[
  M_2(x)\sim C_2\log x.
\]
Ding \cite{Ding} obtained the correct order $\log x$.

Fan and Pomerance \cite{FP} initiated the study of higher
moments of $\omega^*(n)$. They proved that
\[
  M_3(x)\asymp(\log x)^4,
\]
and conjectured that for every fixed integer $k\ge2$, there is a
constant $C_k>0$ such that
\begin{equation}\label{eq:moment-conjecture}
  M_k(x)\sim C_k(\log x)^{2^k-k-1}.
\end{equation}
Very recently, Gabdullin \cite[Theorem~1.1]{Gabdullin} established the predicted order
of magnitude $M_k(x)\asymp_k(\log x)^{2^k-k-1}$ for every fixed $k\ge2$.
Fan and Pollack \cite[p.~3]{FanPollack} noted that an asymptotic formula
was not known for any of these moments.

The moments $M_k(x)$ are intimately related to the counts
\[
  P_k(x):=\#\bigl\{(p_1,\ldots,p_k)\in\mathbb P^k:
       [p_1-1,\ldots,p_k-1]\le x\bigr\},
\]
where $\mathbb P$ is the set of all primes. Fan and Pomerance \cite{FP} also conjectured that
\begin{equation}\label{eq:prime-conjecture}
  P_k(x)\sim\bigl(2^k-k-1\bigr)C_kx(\log x)^{2^k-k-2}
\end{equation}
for every fixed $k\ge2$, where $C_k$ is the same constant as that in
\eqref{eq:moment-conjecture}. As we will see shortly, this conjecture
implies \eqref{eq:moment-conjecture}.

Ding, Guo and Zhang \cite{DGZ} investigated the second moment under the
Elliott--Halberstam conjecture. Fan \cite[Conjecture~4.1]{Fan}
subsequently proposed the constant
\[
  C_2=\frac{\zeta(2)^2\zeta(3)}{\zeta(6)}
     =\frac{105}{4\pi^2}\zeta(3)=3.19708799\ldots,
\]
where $\zeta$ denotes the Riemann zeta function. The purpose of
this short note is to give a proof of \eqref{eq:moment-conjecture}
and \eqref{eq:prime-conjecture} with an explicit constant $C_k$ for
every $k\ge2$ under the Elliott--Halberstam conjecture.

Write $\pi(y)$ for the number of all primes up to $y$, and denote
by $\pi(y;d,a)$ the number of primes $p\le y$ satisfying
$p\equiv a\pmod d$. We shall use the following special case of the
Elliott--Halberstam conjecture \cite{EH}: For every fixed $0<\theta<1$
and $A>0$, we have
\begin{equation*}\tag{EH}\label{eq:EH}
  \sum_{d\le X^\theta}\max_{2\le y\le X}
  \left|\pi(y;d,1)-\frac{\li(y)}{\ph(d)}\right|
  \ll_{\theta,A}\frac{X}{(\log X)^A}
\end{equation*}
for all $X\ge2$. Here $\ph$ denotes Euler's totient function, and
$\li(y)=\int_2^y\mathrm dt/\log t$ is the logarithmic integral function.

For a fixed integer $k\ge2$, define
\begin{align}
  \mathfrak A_k
  &=\prod_p\Biggl[
   \biggl(1-\frac1p\biggr)^{2^k-k}
   \sum_{v\ge0}\frac1{p^v}
      \biggl(v+\frac{p-2}{p-1}\biggr)^k\Biggr],
    \label{eq:arithmetic-factor}\\
  \mathfrak J_k
  &=\frac1{(2^k-k-1)!}\int_{[0,\infty)^k}
   \prod_{\emptyset\ne S\subseteq\{1,\ldots,k\}}
   \biggl(1+\sum_{i\in S}u_i\biggr)^{-1}
   \,\mathrm du_1\cdots\mathrm du_k,
   \label{eq:integral-factor}\\
  C_k&=\mathfrak A_k\mathfrak J_k.
   \label{eq:constant}
\end{align}
We prove below that the product and integral converge and are positive.

Our main result can be summarized as the following theorem.

\begin{theorem}\label{thm:main}
Assume \eqref{eq:EH}, and fix an integer $k\ge2$. Then
\begin{align}
  P_k(x)&\sim\bigl(2^k-k-1\bigr)C_kx(\log x)^{2^k-k-2},
        \label{eq:prime-asymptotic}\\
  M_k(x)&\sim C_k(\log x)^{2^k-k-1},
        \label{eq:moment-asymptotic}
\end{align}
as $x\to\infty$, where $C_k$ is defined by
\eqref{eq:arithmetic-factor}--\eqref{eq:constant}.
\end{theorem}

For $k=2$, an easy calculation shows that the constant $C_2$ in the
theorem indeed agrees with $\zeta(2)^2\zeta(3)/\zeta(6)$, as conjectured
by Fan. For $k=3$, we obtain
\[
 C_3=\left(\left(\frac38-\log 2\right)\zeta(2)+\frac7{16}\zeta(3)\right)
 \prod_p\left(1-\frac2{p^3}+\frac1{p^4}\right)
 =0.0019129436777\ldots\,.
\]
We give the details of both calculations in Section~\ref{sec:constants}.

Counting the multiples of $[p_1-1,\ldots,p_k-1]$ up to $x$ and
using partial summation, we have
\begin{align*}
 M_k(x)=\frac1x\sum_{n\le x}\omega^*(n)^k
 &=\sum_{[p_1-1,\ldots,p_k-1]\le x}\frac1{[p_1-1,\ldots,p_k-1]}
      +O_k\left(\frac{P_k(x)}x\right)\\
 &=\int_1^x\frac{P_k(t)}{t^2}\,\mathrm dt
      +O_k\left(\frac{P_k(x)}x\right).
\end{align*}
Gabdullin \cite[Equ.~(2.1)]{Gabdullin} already showed that
\begin{equation}\label{eq:known-order}
  P_k(x)\asymp_k x(\log x)^{2^k-k-2}
\end{equation}
for every fixed $k\ge2$. Consequently, \eqref{eq:moment-asymptotic}
follows immediately from \eqref{eq:prime-asymptotic}.

The proof of \eqref{eq:prime-asymptotic} starts with the lcm
decomposition used by Gabdullin \cite[(2.6)--(2.7)]{Gabdullin},
which assigns a factor to each nonempty subset of $\{1,\ldots,k\}$.
These $2^k-1$ factors and the $k$ logarithmic denominators from the
prime conditions explain the exponent $2^k-k-1$ in the moment formula.
We first restrict all factors to be at least $x^\delta$, where
$\delta>0$ is fixed and small. After the shared factors have been fixed, each prime has a variable
of its own, and \eqref{eq:EH} can be applied successively to these
variables. To remove the restriction, we refine Gabdullin's
upper-bound argument using a sifted-set variant of Shiu's theorem due
to Pollack \cite[Theorem 1.1]{Pollack}. The least common multiple
condition determines the domain of the integral in \eqref{eq:integral-factor}.

\section{A decomposition of the least common multiple}\label{sec:lcm}

Fix an integer $k\ge2$ throughout the proof, and write
$[k]=\{1,\ldots,k\}$. Unless otherwise stated, $S$ runs over the
nonempty subsets of $[k]$, and all integer variables are positive.
The implied constants may depend on $k$. For any positive integer
$n$ and any prime $p$, we write $v_p(n)$ for the $p$-adic valuation
of $n$ at $p$.

We use the decomposition in \cite[(2.6)--(2.7)]{Gabdullin}.
For positive integers $b_1,\ldots,b_k$ and a nonempty
$S\subseteq[k]$, define
\[
 a_S:=\prod_p p^{v_p(a_S)},
\]
where
\begin{equation}\label{eq:valuation}
 v_p(a_S):=\#\bigl\{j\ge1:\{\ell:v_p(b_\ell)\ge j\}=S\bigr\}.
\end{equation}
Then we have
\begin{equation}\label{eq:coordinates}
 b_i=\prod_{i\in S}a_S,\qquad [b_1,\ldots,b_k]=\prod_S a_S,
\end{equation}
and
\begin{equation}\label{eq:coprime}
 \gcd(a_S,a_T)=1\quad\text{if neither $S\subseteq T$ nor $T\subseteq S$.}
\end{equation}
We give a short proof of these. Fix a prime $p$ and assume, without loss of generality,
that $v_p(b_1)\ge v_p(b_2)\ge\cdots\ge v_p(b_k)$, and set $b_{k+1}=1$.
Then $v_p(a_S)=0$ unless $S=\{1,\ldots,s\}$ for some $1\le s\le k$,
in which case we have $v_p(a_S)=v_p(b_s)-v_p(b_{s+1})$.
It follows that for every $1\le i\le k$, we have
\[
 v_p\left(\prod_{i\in S}a_S\right)
 =\sum_{s=i}^k(v_p(b_s)-v_p(b_{s+1}))=v_p(b_i)
\]
and
\[
 v_p\left(\prod_S a_S\right)
 =\sum_{s=1}^k(v_p(b_s)-v_p(b_{s+1}))=v_p(b_1)
 =v_p([b_1,\ldots,b_k]).
\]
If there is some prime $p\mid\gcd(a_S,a_T)$, then there are
$j_S,j_T\ge1$ such that
\begin{align*}
 S&=\{\ell:v_p(b_\ell)\ge j_S\},\\
 T&=\{\ell:v_p(b_\ell)\ge j_T\}.
\end{align*}
It is evident that $S\subseteq T$ when $j_S\ge j_T$ and $T\subseteq S$
when $j_T\ge j_S$. Thus both \eqref{eq:coordinates} and \eqref{eq:coprime} hold.

Conversely, given any tuple $(a_S)$ satisfying \eqref{eq:coprime}, one can
define the tuple $(b_1,\ldots,b_k)$ using \eqref{eq:coordinates}.
Fix a prime $p$ and assume
$v_p(b_{i_1})\ge v_p(b_{i_2})\ge\cdots\ge v_p(b_{i_k})$,
where $\{i_1,\ldots,i_k\}=[k]$. Put $i_{k+1}=k+1$ and $b_{k+1}=1$.
Suppose first that $p\mid a_S$. By \eqref{eq:coprime}, every $T$
with $p\mid a_T$ satisfies either $T\subseteq S$ or $S\subsetneq T$.
Thus for every $1\le i\le k$, we have
\[
 v_p(b_i)=\sum_{i\in T\subseteq S}v_p(a_T)
          +\sum_{S\subsetneq T\subseteq[k]}v_p(a_T)
\]
if $i\in S$ and
\[
 v_p(b_i)=\sum_{\substack{S\subsetneq T\subseteq[k]\\i\in T}}v_p(a_T)
\]
if $i\notin S$. Thus, if there are $1\le m<n\le k$ such that
$i_m\notin S$ and $i_n\in S$, then
\[
 \sum_{i_n\in T\subseteq S}v_p(a_T)
 +\sum_{\substack{S\subsetneq T\subseteq[k]\\i_m\notin T}}v_p(a_T)
 =v_p(b_{i_n})-v_p(b_{i_m})\le0,
\]
which is impossible since the first sum contains $v_p(a_S)>0$.
Hence $v_p(a_S)\ne0$ only when $S=\{i_1,i_2,\ldots,i_s\}$ for some
$1\le s\le k$. For every such initial segment $S$, whether or not
$p\mid a_S$, we now have
\[
 v_p(b_{i_s})-v_p(b_{i_{s+1}})
 =\sum_{i_s\in T\subseteq S}v_p(a_T)
 +\sum_{\substack{S\subsetneq T\subseteq[k]\\i_{s+1}\notin T}}v_p(a_T)
 =v_p(a_S),
\]
since the only possible $T$ in the sums with $v_p(a_T)\ne0$ is $T=S$.
Thus $v_p(a_S)$ agrees with the definition \eqref{eq:valuation}.
Summing these differences gives $\sum_S v_p(a_S)=v_p(b_{i_1})$,
which also proves the second equality in \eqref{eq:coordinates}.
We have shown that \eqref{eq:coordinates} and \eqref{eq:coprime} give a
bijection between the tuples $(b_1,\ldots,b_k)\in\mathbb N^k$ and the
tuples $(a_S)\in\mathbb N^{2^k-1}$ satisfying \eqref{eq:coprime}.

Now we apply this setup with $b_i=p_i-1$.
If $\one_{\mathbb P}$ denotes the indicator function of $\mathbb P$, then
\begin{equation}\label{eq:tuple-count}
 P_k(x)=
 \sum_{\substack{\prod_S a_S\le x\\\text{\eqref{eq:coprime} holds}}}
 \prod_{i=1}^k\one_{\mathbb P}\!\left(1+\prod_{i\in S}a_S\right).
\end{equation}
We shall show in the next section that for every fixed
$0<\delta<1/(2^k-1)$, the contribution from the tuples $(a_S)$ such
that $a_S\le x^\delta$ for some $S$, divided by $x(\log x)^{2^k-k-2}$,
has upper limit $O_k(\sqrt\delta)$ as $x\to\infty$. It will therefore
suffice to estimate the part with every $a_S\ge x^\delta$, which will
be carried out in Section~4. Eventually we will let $\delta\to0^+$
to obtain the asymptotic for $P_k(x)$ asserted in Theorem~\ref{thm:main}.
In the proof we will make use of the upper bound estimate in
\eqref{eq:known-order}:
\begin{equation}\label{eq:known-upper}
 P_j(y)\ll_j y\bigl(\log(2y)\bigr)^{2^j-j-2}\qquad (j\ge2),
\end{equation}
proved in \cite[Sections~2 and~4]{Gabdullin}.
For $j=1$, Chebyshev's estimate gives
\[
 P_1(y)=\pi(y+1)\ll\frac y{\log(2y)}.
\]

\section{Tuples with a small coordinate}

We first give a sieve estimate in which one factor is restricted.
For an integer $r\ge1$, let $\tau_r(n)$ denote the number of ordered
factorizations of $n$ into $r$ positive integers. For $r\ge2$, put
\[
 \tau_r(n;Y)=\sum_{\substack{d\mid n\\d\le Y}}\tau_{r-1}(n/d)
 =\#\{(d_1,\ldots,d_r)\in\mathbb N^r:d_1\le Y
       \text{ and } d_1\cdots d_r=n\}.
\]

\begin{lemma}\label{lem:restricted-factors}
Let $r\ge2$ be a fixed integer and $K\ge0$ a fixed real number. Uniformly for integers $V\ge1$ and
real numbers $1\le Y\le X$, $X\ge2$, we have
\begin{equation}\label{eq:restricted-factors}
 \sum_{\substack{n\le X\\Vn+1\in\mathbb P}}
 \frac{\tau_r(n;Y)}n\left(\frac n{\ph(n)}\right)^K
 \ll_{r,K}\frac V{\ph(V)}
 \sqrt{\frac{\log(2Y)}{\log(2X)}}\,\bigl(\log(2X)\bigr)^{r-1}.
\end{equation}
\end{lemma}

\begin{proof}
For every fixed integer $\ell\ge1$, we have, uniformly for integers $q\ge1$,
\begin{equation}\label{eq:boundary-prime-count}
 \sum_{\substack{n\le Z\\qn+1\in\mathbb P}}
 \tau_\ell(n)\left(\frac n{\ph(n)}\right)^K
 \ll_{\ell,K}\frac q{\ph(q)}Z\bigl(\log(2Z)\bigr)^{\ell-2},
 \qquad Z\ge2.
\end{equation}
This follows from \cite[Theorem~1.1]{Pollack} as the contribution
from $n\le\sqrt Z$ is at most
\[
 \sum_{n\le\sqrt Z}\tau_\ell(n)\left(\frac n{\ph(n)}\right)^K
 \ll_{\ell,K}\sqrt Z\bigl(\log(2Z)\bigr)^{\ell-1},
\]
while the rest of the contribution does not exceed
\begin{align*}
 \sum_{\substack{n\le Z\\
 p\le\sqrt Z,\,p\nmid q\implies n\not\equiv-q^{-1}\pmod p}}
 \tau_\ell(n)\left(\frac n{\ph(n)}\right)^K
 &\ll_{\ell,K}\frac Z{\log(2Z)}\bigl(\log(2Z)\bigr)^\ell
 \exp\left(-\sum_{\substack{p\le\sqrt Z\\p\nmid q}}\frac1p\right)\\
 &\ll Z\bigl(\log(2Z)\bigr)^{\ell-2}\frac q{\ph(q)}.
\end{align*}
Combining these estimates yields \eqref{eq:boundary-prime-count}.

By partial summation, we have
\begin{equation}\label{eq:boundary-prime-harmonic}
 \sum_{\substack{n\le Z\\qn+1\in\mathbb P}}
 \frac{\tau_\ell(n)}n\left(\frac n{\ph(n)}\right)^K
 \ll_{\ell,K}\frac q{\ph(q)}\bigl(\log(2Z)\bigr)^{\ell-1},
 \qquad \ell\ge2.
\end{equation}
The case $\ell=1$ of \eqref{eq:boundary-prime-count} also gives
\begin{equation}\label{eq:boundary-one-factor}
 \sum_{\substack{Y<n\le X\\qn+1\in\mathbb P}}
 \frac1n\left(\frac n{\ph(n)}\right)^K
 \ll_K\frac q{\ph(q)}\log\frac{2\log(2X)}{\log(2Y)}.
\end{equation}

Expand $n=d_1\cdots d_r$ with $d_1\le Y$. If every $d_j\le Y$, then
$n\le Y^r$, and \eqref{eq:boundary-prime-harmonic}, applied with
$Z=\max(2,Y^r)$, bounds the contribution to
\eqref{eq:restricted-factors} from these terms by
\[
 \ll_{r,K}\frac V{\ph(V)}\bigl(\log(2Y)\bigr)^{r-1}.
\]
Otherwise, choose $2\le j\le r$ with $d_j>Y$ and fix the other factors.
Since
\[
 \frac n{\ph(n)}\le\prod_{h=1}^r\frac{d_h}{\ph(d_h)},\qquad
 \frac q{\ph(q)}\le\frac V{\ph(V)}\prod_{h\ne j}\frac{d_h}{\ph(d_h)},
\]
where $q=V\prod_{h\ne j}d_h$, \eqref{eq:boundary-one-factor} implies
that the remaining contribution is
\begin{align*}
 &\le\sum_{d_1\le Y}\frac1{d_1}\left(\frac{d_1}{\ph(d_1)}\right)^K
 \sum_{j=2}^r\sum_{\substack{d_h\le X\\h\ne1,j}}
 \prod_{h\ne1,j}\frac1{d_h}\left(\frac{d_h}{\ph(d_h)}\right)^K
 \sum_{\substack{Y<d_j\le X\\qd_j+1\in\mathbb P}}
 \frac1{d_j}\left(\frac{d_j}{\ph(d_j)}\right)^K\\
 &\ll_{r,K}\frac V{\ph(V)}\log\frac{2\log(2X)}{\log(2Y)}
 \sum_{d_1\le Y}\frac1{d_1}\left(\frac{d_1}{\ph(d_1)}\right)^{K+1}
 \sum_{j=2}^r\sum_{\substack{d_h\le X\\h\ne1,j}}
 \prod_{h\ne1,j}\frac1{d_h}\left(\frac{d_h}{\ph(d_h)}\right)^{K+1}\\
 &\ll_{r,K}\frac V{\ph(V)}\log(2Y)\bigl(\log(2X)\bigr)^{r-2}
 \log\frac{2\log(2X)}{\log(2Y)}.
\end{align*}
Here the sum over the $d_h$ with $h\ne1,j$ is over all such factors
independently, and in the last step we used
\[
 \sum_{d\le U}\frac1d\left(\frac d{\ph(d)}\right)^{K+1}
 \le\prod_{p\le U}\left(1+\frac{(1-1/p)^{-K-1}}{p-1}\right)
 \ll_K\log(2U).
\]
It follows that the left side of \eqref{eq:restricted-factors} is
\[
 \ll_{r,K}\frac V{\ph(V)}
 \left(\left(\frac{\log(2Y)}{\log(2X)}\right)^{r-1}
 +\frac{\log(2Y)}{\log(2X)}\log\frac{2\log(2X)}{\log(2Y)}\right)
 \bigl(\log(2X)\bigr)^{r-1}.
\]
Since $1\le Y\le X$, the elementary inequality
$t^{r-1}+t\log(2/t)\ll_r\sqrt t$ for $0<t\le1$ proves the lemma.
\end{proof}

Write $N=2^k-1$ for the number of coordinates $a_S$.
The next lemma bounds the contribution to $P_k(x)$ from those tuples
$(a_S)$ with $a_S\le x^\delta$ for some $S$.

\begin{lemma}\label{lem:boundary}
For every $0<\delta<1/N$, we have
\begin{equation}\label{eq:boundary-count}
 \limsup_{x\to\infty}\frac{1}{x(\log x)^{2^k-k-2}}
 \sum_{\substack{[p_1-1,\ldots,p_k-1]\le x\\
 \min_{\varnothing\ne S\subseteq[k]}a_S\le x^\delta}}1
 \ll_k\sqrt\delta.
\end{equation}
\end{lemma}

\begin{proof}
We refine the upper bound argument in \cite[Section~4]{Gabdullin}.
Tuples with repeated primes contribute $O_k(P_{k-1}(x))$, which is
$o_k(x(\log x)^{2^k-k-2})$ by \eqref{eq:known-upper} when $k>2$.
When $k=2$, we use
\[
 P_1(x)=\pi(x+1)\ll\frac x{\log(2x)}.
\]
We may therefore assume that $p_1,\ldots,p_k$ are distinct.

Let $Y=x^\delta$. Choose a nonempty $T\subseteq[k]$ for which $a_T$
is maximal and put $t=|T|$. After permuting the indices, we may suppose
that $T=\{k-t+1,\ldots,k\}$. If $a_T\le Y$, then every coordinate
is at most $x^\delta$, and hence $[p_1-1,\ldots,p_k-1]\le Y^N$.
By \eqref{eq:known-upper}, this contribution is
\[
 \le P_k(Y^N)\ll_k Y^N\bigl(\log(2Y^N)\bigr)^{2^k-k-2}
 =o_{k,\delta}\bigl(x(\log x)^{2^k-k-2}\bigr).
\]
Thus we may assume that $a_T>x^\delta$.

For $1\le i\le k-t$, write
\[
 n_i=\prod_{\min S=i}a_S,\qquad
 Q_i=\prod_{\substack{i\in S\\\min S<i}}a_S.
\]
Then $p_i=Q_in_i+1$, and the factorization of $n_i$ has
$r_i=2^{k-i}\ge2$ labelled factors $a_S$. Apart from $a_T$, the
remaining coordinates $a_S$ are
indexed by the nonempty proper subsets of $T$. Their number is
\[
 w=2^t-2.
\]
Put
\[
 G=\prod_{i=1}^{k-t}n_i,\qquad
 D=\prod_{\varnothing\ne S\subsetneq T}a_S.
\]
The maximality of $a_T$ implies $GD\le a_T^{N-1}$. Inserting this into
\[
 a_TGD=[p_1-1,\ldots,p_k-1]\le x
\]
yields $GD\le x^{1-1/N}$.

Fix all coordinates other than $a_T$. For $j\in T$, put
\[
 c_j=\prod_{\substack{j\in S\\S\ne T}}a_S.
\]
We must count integers $a_T\le x/(GD)$ for which all $t$ numbers
$p_j=c_ja_T+1$ are prime. The coefficients $c_j$ are distinct because
the primes are distinct. For distinct $i,j\in T$, define
\[
 U_{ij}=\prod_{\substack{i\in S\\j\not\in S}}a_S,\qquad
 \Delta=D\prod_{\substack{i<j\\i,j\in T}}|U_{ij}-U_{ji}|.
\]
The condition \eqref{eq:coprime} among coordinates other than $a_T$
gives $\gcd(U_{ij},U_{ji})=1$. In addition, if $U_{ij}=U_{ji}$, then
\[
 p_i-1=U_{ij}\prod_{i,j\in S}a_S
 =U_{ji}\prod_{i,j\in S}a_S=p_j-1,
\]
contradicting our assumption that $p_1,\ldots,p_k$ are distinct.
So $\Delta\ne0$. Factoring the common coordinates from each $c_i-c_j$
shows that every prime divisor of
\[
 \prod_{j\in T}c_j\prod_{\substack{i<j\\i,j\in T}}|c_i-c_j|
\]
divides $G\Delta$. Since $x/(GD)\ge x^{1/N}$, Brun's upper bound
sieve therefore shows that the number of $a_T\le x/(GD)$ for which
all $t$ numbers $c_ja_T+1$ are prime is
\begin{equation}\label{eq:boundary-largest-sieve}
 \ll_k\frac{x}{GD(\log(2x))^t}
       \left(\frac{\Delta}{\ph(\Delta)}\right)^t
       \prod_{i=1}^{k-t}\left(\frac{n_i}{\ph(n_i)}\right)^t.
\end{equation}
This is the same sieve application as in
\cite[Section~4, preceding (4.8)]{Gabdullin}.

To sum the bound in \eqref{eq:boundary-largest-sieve}, we also need
the following estimate, uniformly in the fixed coordinates $a_S\le x$
with $\min S\le k-t$. For every fixed $h\ge0$,
\begin{equation}\label{eq:boundary-discriminant-mean}
 \sum_{\substack{a_S\le x\ (\varnothing\ne S\subsetneq T)\\
                  \Delta\ne0}}
 \frac1D\left(\frac{\Delta}{\ph(\Delta)}\right)^h
 \ll_{k,h}\bigl(\log(2x)\bigr)^w.
\end{equation}
The sum retains \eqref{eq:coprime} among coordinates other than $a_T$.
We use the argument of \cite[Lemma~4.1]{Gabdullin}, giving the proof
to record the uniformity and the dependence on $h$. If $t=1$, then
$T=\{k\}$, $\Delta=1$, and there are no free coordinates, so the sum is at most $1$.
Suppose that $t\ge2$ and write
\[
 L=\log(2x),\qquad Z=\exp\left(\frac L{(\log(3L))^{h+1}}\right).
\]
Since $\Delta\le x^{O_k(1)}$, Mertens' estimate gives
$(\Delta/\ph(\Delta))^h\ll_{k,h}(\log(3L))^h$.
Thus the contribution from the terms with some $a_S\le Z$ is
\[
 \ll_{k,h}(\log(3L))^h\log(2Z)L^{w-1}\ll_{k,h}L^w.
\]
For the remaining terms, every free coordinate $a_S$ exceeds $Z$.
By Mertens' estimate and $\omega(\Delta)\le2\log\Delta\ll_k L$,
we have
\[
 \prod_{\substack{p\mid\Delta\\p>\sqrt L}}
       \left(1-\frac1p\right)^{-h}
 \le\prod_{\sqrt L<p\le L^2}\left(1-\frac1p\right)^{-h}
 \cdot\left(1-\frac1{L^2}\right)^{-h\omega(\Delta)}
 \ll_{k,h}1.
\]
Writing $W=\prod_{p\le\sqrt L}p$, we have
\begin{align*}
 \sum_{\substack{Z<a_S\le x\ (\varnothing\ne S\subsetneq T)\\
                  \Delta\ne0}}
 \frac1D\left(\frac{\Delta}{\ph(\Delta)}\right)^h
 &\ll_{k,h}\sum_{\substack{Z<a_S\le x\ (\varnothing\ne S\subsetneq T)\\
                  \Delta\ne0}}
 \frac1D\prod_{p\mid(\Delta,W)}\left(1+\frac{C_h}p\right)\\
 &=\sum_{\substack{d<Z\\d\mid W}}\frac{C_h^{\omega(d)}}d
 \sum_{\substack{Z<a_S\le x\ (\varnothing\ne S\subsetneq T)\\
                  \Delta\ne0\\d\mid\Delta}}\frac1D
\end{align*}
for a constant $C_h>0$, since every $d\mid W$ satisfies
$d\le W=\exp(O(\sqrt L))<Z$ for sufficiently large $x$.
For each prime $p\mid W$, the condition $p\mid\Delta$ either sets a
free coordinate $a_S$ congruent to zero modulo $p$, or requires
$U_{ij}\equiv U_{ji}\pmod p$ for some $i,j\in T$ with $i<j$. In the latter case,
since $\gcd(U_{ij},U_{ji})=1$, we know $p\nmid U_{ij}U_{ji}$.
The free coordinate $a_{\{i\}}\mid U_{ij}$ then has a unique residue
modulo $p$ once the others are fixed. Thus there are at most $B_t p^{w-1}$
possible free residue choices modulo $p$, where $B_t=w+\binom{t}{2}$.
By the Chinese remainder theorem, there are at most
$B_t^{\omega(d)}d^{w-1}$ possible free residue choices modulo
each $d\mid W$. In any fixed residue class $b\pmod d$,
\[
 \sum_{\substack{Z<a\le x\\a\equiv b\pmod d}}\frac1a\ll\frac Ld.
\]
Hence
\[
 \sum_{\substack{Z<a_S\le x\ (\varnothing\ne S\subsetneq T)\\
                  \Delta\ne0}}
 \frac1D\left(\frac{\Delta}{\ph(\Delta)}\right)^h
 \ll_{k,h} L^w\sum_{\substack{d<Z\\d\mid W}}\frac{(B_tC_h)^{\omega(d)}}{d^2}
 \ll_{k,h}L^w.
\]
Together with the estimate for the terms with some $a_S\le Z$,
this proves \eqref{eq:boundary-discriminant-mean}.

Since $a_T>Y$, the condition
\[
 \min_{\varnothing\ne S\subseteq[k]}a_S\le Y
\]
implies that there is a nonempty $B\ne T$ such that $a_B\le Y$.
Suppose first that $B\subsetneq T$. By Cauchy--Schwarz and
\eqref{eq:boundary-discriminant-mean} with $h=2t$, the sum over free
coordinates arising from \eqref{eq:boundary-largest-sieve} is
\[
 \le\left(\sum\frac1D\left(\frac{\Delta}{\ph(\Delta)}\right)^{2t}\right)^{1/2}
    \left(\sum_{a_B\le Y}\frac1D\right)^{1/2}
 \ll_k\sqrt{\frac{\log(2Y)}{\log(2x)}}\,\bigl(\log(2x)\bigr)^w.
\]
Here both sums retain the other coordinate ranges, and enlarging them
only increases the upper bound. It follows that the count of these
coordinates in this case is
\begin{equation}\label{eq:boundary-sum}
 \ll_k x\bigl(\log(2x)\bigr)^{w-t}\sqrt{\frac{\log(2Y)}{\log(2x)}}
 \sum\prod_{i=1}^{k-t}\frac1{n_i}
        \left(\frac{n_i}{\ph(n_i)}\right)^t,
\end{equation}
where the sum runs over the coordinates defining $n_1,\ldots,n_{k-t}$.
Since $n_i$ divides $p_i-1$, we may enlarge the range of $n_i$ to
$n_i\le x$. If $k=t$, the sum in \eqref{eq:boundary-sum} is at most $1$.
Otherwise, once the factorizations of $n_1,\ldots,n_{i-1}$ are fixed,
$Q_i$ is fixed, and there are at most $\tau_{r_i}(n_i)$ possible
factorizations of $n_i$. In the sums below, the star indicates that
each $n_i$ is counted with all its labelled factorizations
$n_i=\prod_{\min S=i}a_S$ and that $Q_i n_i+1\in\mathbb P$ for every
indicated $i$. Applying \eqref{eq:boundary-prime-harmonic} successively
for $i=k-t,\ldots,1$ and using
$Q_1=1$ and the relations
\[
 Q_i\mid\prod_{j<i}n_j,\qquad
 \frac{Q_i}{\ph(Q_i)}\le\prod_{j<i}\frac{n_j}{\ph(n_j)},
\]
we find that the sum in \eqref{eq:boundary-sum} is
\begin{align*}
 &\ll_k\bigl(\log(2x)\bigr)^{r_{k-t}-1}
 \sideset{}{^*}\sum_{n_1,\ldots,n_{k-t-1}\le x}
 \prod_{i=1}^{k-t-1}\frac1{n_i}
        \left(\frac{n_i}{\ph(n_i)}\right)^{t+1}\\
 &\ll_k\bigl(\log(2x)\bigr)^{r_{k-t}-1+r_{k-t-1}-1}
 \sideset{}{^*}\sum_{n_1,\ldots,n_{k-t-2}\le x}
 \prod_{i=1}^{k-t-2}\frac1{n_i}
        \left(\frac{n_i}{\ph(n_i)}\right)^{t+2}\\
 &\quad\vdots\\
 &\ll_k\bigl(\log(2x)\bigr)^{\sum_{i=1}^{k-t}(r_i-1)}.
\end{align*}
Here we stop after $k-t$ steps, so only the first step is needed
if $k-t=1$. Inserting this into \eqref{eq:boundary-sum} shows that the count
in this case is
\begin{equation}\label{eq:boundary-nonmaximum}
 \ll_k x\bigl(\log(2x)\bigr)^{2^k-k-2}
 \sqrt{\frac{\log(2Y)}{\log(2x)}}
 =\bigl(\sqrt\delta+o_\delta(1)\bigr)x\bigl(\log(2x)\bigr)^{2^k-k-2},
\end{equation}
since
\[
 w-t+\sum_{i=1}^{k-t}(r_i-1)
 =(2^t-2)-t+(2^k-2^t-k+t)=2^k-k-2.
\]

Suppose next that $B\not\subseteq T$. Then $j=\min B\le k-t$, and
$a_B$ is one of the $r_j$ factors of $n_j$.
We use \eqref{eq:boundary-discriminant-mean} with $h=t$ for the free
coordinates and repeat the same calculations, retaining $a_B\le Y$
until we sum over the factors of $n_j$. Taking $a_B$ as the first
factor, we have $\tau_{r_j}(n_j;Y)$ in place of $\tau_{r_j}(n_j)$.
By Lemma~\ref{lem:restricted-factors} with $V=Q_j$ and $X=x$, we gain
the factor $\sqrt{\log(2Y)/\log(2x)}$, so the count in this case is
again bounded above by \eqref{eq:boundary-nonmaximum}.

Collecting the above counts and summing over the finitely many choices
of $B,T$ yield
\[
 \sum_{\substack{[p_1-1,\ldots,p_k-1]\le x\\
 \min_{\varnothing\ne S\subseteq[k]}a_S\le x^\delta}}1
 \ll_k \bigl(\sqrt\delta+o_\delta(1)\bigr)x(\log x)^{2^k-k-2},
\]
from which \eqref{eq:boundary-count} follows instantly.
\end{proof}

\section{Proof of Theorem~\ref{thm:main}}

Fix $0<\delta<1/N$. In view of Lemma~\ref{lem:boundary}, it remains to count the tuples in \eqref{eq:tuple-count} for which
\[
 a_S\ge x^\delta\qquad(S\ne\varnothing)
\]
and let $\delta\to0^+$ in the end. Denote this count by $P_{k,\delta}(x)$.

\subsection{The prime sums}

Fix $0<\eta<1$ and divide each coordinate into intervals
$[A_S,(1+\eta)A_S)$, starting at $x^\delta$. We consider boxes that
meet $\prod_Sa_S\le x$. All their coordinates are $O_k(x)$,
and the total number of such boxes is $O_{k,\eta}((\log x)^N)$. Write $V$ for the ordinary
volume of one such box.

Fix also $z\ge2$. For the moment, impose \eqref{eq:coprime} only at
primes $p\le z$. Expanding these finitely many conditions gives
a finite linear combination of the restrictions
\[
 d_S\mid a_S,
 \qquad d_S\mid\prod_{p\le z}p.
\]
The integers $d_S$ are fixed while $x\to\infty$.

Write $a_i=a_{\{i\}}$, $A_i=A_{\{i\}}$ and $d_i=d_{\{i\}}$.
Fix all coordinates with $|S|\ge2$. For $1\le i\le k$, put
\[
 Q_i=\prod_{\substack{i\in S\\|S|\ge2}}a_S,
 \qquad
 M_i=\prod_{\substack{i\in S\\|S|\ge2}}A_S.
\]
We need to count $p_i=Q_i a_i+1\in\mathbb P$ with $a_i\in[A_i,(1+\eta)A_i)$.
The restrictions on the different $a_i$ are now separate.
Under the restriction $d_i\mid a_i$, we replace this count by
\begin{equation}\label{eq:singleton-main}
 \frac{Q_i}{\ph(d_iQ_i)}
 \int_{A_i}^{(1+\eta)A_i}
       \frac{\mathrm du}{\log(Q_i u+1)}.
\end{equation}
We verify below that the error terms incurred by this replacement
are negligible under \eqref{eq:EH} after summing over the other coordinates.

Fix $i$ and put $r=2^{k-1}-1$.
There are $r$ coordinates in the product defining $Q_i$. Their
factorizations give multiplicity at most $\tau_r(Q_i)$.
Choose a fixed constant $c_k$ so that $Q_i a_i+1\le c_kA_iM_i$
throughout the box, and put
\[
 E(Q)=\max_{2\le t\le c_kA_iM_i}
 \left|\pi(t;d_iQ,1)-\frac{\li(t)}{\ph(d_iQ)}\right|.
\]
Taking left limits at both endpoints of the half-open interval for
$p_i$, we see that the error in \eqref{eq:singleton-main} is at most
$2E(Q_i)$ in absolute value. Since $A_i\ge x^\delta$ and
$A_iM_i\le\prod_S A_S\le x$, we have, for $Q\asymp_k M_i$,
\[
 \frac{d_iQ}{(c_k A_iM_i)^{1-\delta/2}}
 \ll_{k,z}\frac{(A_iM_i)^{\delta/2}}{A_i}\le x^{-\delta/2}.
\]
In particular, $d_iQ\le(c_k A_iM_i)^{1-\delta/2}$ for sufficiently
large $x$. Also, $\log(A_iM_i)\asymp_{k,\delta}\log x$.
Thus \eqref{eq:EH} gives, for every fixed $B>0$,
\[
 \sum_{Q\asymp_k M_i}E(Q)
 \ll_{k,\delta,z,B}\frac{A_iM_i}{(\log x)^B}.
\]
The Brun--Titchmarsh inequality at $c_k A_iM_i$ also gives
$E(Q)\ll_{k,\delta,z}A_iM_i/(\ph(Q)\log x)$. Using
\[
 \tau_r(Q)^2\le\tau_{r^2}(Q),
 \qquad
 \sum_{Q\asymp_k M_i}\tau_{r^2}(Q)\frac Q{\ph(Q)}
 \ll_k M_i\bigl(\log(2M_i)\bigr)^{r^2-1},
\]
and taking $B=2A+r^2$, we have by Cauchy's inequality that
\begin{align}
 \sum_{Q\asymp_k M_i}\tau_r(Q)E(Q)
 &\ll_{k,\delta,z}\left(\sum_{Q\asymp_k M_i}\tau_{r^2}(Q)\frac Q{\ph(Q)}\right)^{1/2}
 \left(\frac{A_i}{\log x}\sum_{Q\asymp_k M_i}E(Q)\right)^{1/2}\notag\\
 &\ll_{k,\delta,z,A}\frac{A_iM_i}{(\log x)^A}\label{eq:weighted-eh}
\end{align}
for every fixed $A>0$.

Each prime count in the box, and each main term in
\eqref{eq:singleton-main}, is $O_{k,\delta,z,\eta}(A_i)$, since
$Q_i/\ph(Q_i)\ll\log\log(3x)$.
When replacing the count of $a_i$, we use this bound for the other
$k-1$ factors. For a fixed value of $Q_i$, the remaining nonsingleton
coordinates have $O_{k,\eta}\bigl(V/(M_i\prod_j A_j)\bigr)$ choices,
where $A_j=A_{\{j\}}$. Thus the cost of replacing the count of $a_i$
by the main term in \eqref{eq:singleton-main} is
\[
 \ll_{k,\delta,z,\eta}
 \frac V{A_iM_i}
 \sum_{Q\asymp_k M_i}\tau_r(Q)E(Q)
 \ll_{k,\delta,z,\eta,A}\frac{V}{(\log x)^A}.
\]
Applying this with $i=1,\ldots,k$ successively proves that all prime counts may be replaced by
\eqref{eq:singleton-main}, with an arbitrarily large power of $\log x$
saved in the error.

\subsection{The arithmetic factor}

Throughout a fixed box,
\[
 \log(Q_i a_i+1)=\log(A_iM_i)+O_k(1).
\]
All these logarithms are $\gg_{k,\delta}\log x$. It remains to average
the arithmetic factors in \eqref{eq:singleton-main} over the
nonsingleton coordinates.

For a prime $p>z$, let
\[
 \mathcal B_p=\{S:|S|\ge2,\ p\mid a_S\}.
\]
The factor at $p$ in $\prod_i Q_i/\ph(d_iQ_i)$ is
\[
 f_p(\mathcal B_p)
 =\left(1-\frac1p\right)^{-\left|\bigcup_{S\in\mathcal B_p}S\right|}.
\]
Here $f_p(\varnothing)=1$, and every other value is
$1+O_k(1/p)$. Expand this function in the indicators
$\prod_{S\in\mathcal U}\one_{p\mid a_S}$, where $\mathcal U$
ranges over collections of subsets $S\subseteq[k]$ with $|S|\ge2$. For nonempty
$\mathcal U$, the coefficient is $O_k(1/p)$. Hence the resulting
divisor expansion is absolutely summable after each coefficient
is divided by the product of the corresponding moduli, since each prime contributes
$1+O_k(p^{-2})$. The primes $p\le z$ give only finitely many
additional divisibility conditions.

This expansion has a uniform mean in the boxes under consideration.
Indeed, for each nonsingleton coordinate $S$ and $d\le2A_S$,
\[
 \frac{\#\{n\in[A_S,(1+\eta)A_S):d\mid n\}}{\eta A_S}
 \le\frac{1+2/\eta}{d},
\]
and the left side is zero for $d>(1+\eta)A_S$. For fixed $d$ it tends
to $1/d$ as $A_S\to\infty$. Absolute convergence therefore permits
termwise averaging, uniformly as the least $A_S$ tends to infinity.

Let $\mathfrak A_k(z)$ denote the resulting mean after summing the
finite expansion for $p\le z$. Taking $A>k$ in \eqref{eq:weighted-eh},
we see that the count in a box with only the coprimality conditions at $p\le z$ is
\begin{equation}\label{eq:box-main}
 \bigl(\mathfrak A_k(z)+o_{k,\delta,z,\eta}(1)\bigr)
 \frac V{\prod_{i=1}^k\log(A_iM_i)}.
\end{equation}
The error is uniform over these boxes.

We compute the factors of $\mathfrak A_k(z)$. At a prime
$p\le z$, its factor is $(1-1/p)^{-k}$ times the proportion
of coordinate residues satisfying \eqref{eq:coprime} at $p$
and for which all $1+\prod_{i\in S}a_S$ are nonzero modulo $p$.
Indeed, if $p\nmid d_i$, the factor at $p$ in $Q_i/\ph(d_iQ_i)$ is
\[
 \left(1-\frac1p\right)^{-1}
 \frac1p\#\{a\bmod p:p\nmid Q_i a+1\}.
\]
If $p\mid d_i$, the additional restriction $a\equiv0\pmod p$
gives $1/(p-1)$, as required. The assertion follows by
inclusion--exclusion.

Put $b=(p-2)/(p-1)$ and write
$e_i=v_p\bigl(\prod_{i\in S}a_S\bigr)$.
If $e_i>0$, the condition $p\nmid Q_i a_i+1$ is automatic.
If $e_i=0$, exactly one of the $p-1$ nonzero residue classes for
$a_i$ is excluded, leaving a proportion $b$. These choices are separate for the different $i$.

Each coordinate valuation vector has density
$(1-1/p)^Np^{-\sum_Sv_p(a_S)}$.
By the decomposition in \eqref{eq:coordinates}--\eqref{eq:coprime},
the allowed coordinate valuations are in bijection with
$(e_1,\ldots,e_k)$, and $\sum_Sv_p(a_S)=\max_i e_i$.
The weighted number of tuples with $0\le e_i\le v$ is $(v+b)^k$,
with weight $b$ for a zero entry.
Summing by the maximum valuation gives the factor
\[
 \left(1-\frac1p\right)^{N-k+1}
   \sum_{v\ge0}\frac{(v+b)^k}{p^v}.
\]
This is the factor in \eqref{eq:arithmetic-factor}. It is positive,
and the terms $v=0,1$ show that it is $1+O_k(p^{-2})$.

At a prime $p>z$, the mean of $f_p$ is likewise
$1+O_k(p^{-2})$, since $\mathcal B_p$ is nonempty with
proportion $O_k(1/p)$. Consequently,
\[
 \lim_{z\to\infty}\mathfrak A_k(z)=\mathfrak A_k>0.
\]
This also proves the asserted absolute convergence of
\eqref{eq:arithmetic-factor}.

\subsection{Restoring the coprimality conditions}

Fix two incomparable sets $S,T$. For
$z<p\le x^{\delta/2}$, require $p\mid a_S,a_T$.
The Brun--Titchmarsh inequality in each singleton coordinate gives
its interval length divided by $\log x$, multiplied by
$Q_i/\ph(Q_i)$. If that coordinate is required to be divisible by
$p$, the remaining interval has length $\gg_\eta x^{\delta/2}$
and the bound gains a factor $O(1/p)$, since
$\ph(pQ_i)\ge(p-1)\ph(Q_i)$.
For the nonsingleton coordinates use
\[
 \prod_i\frac{Q_i}{\ph(Q_i)}
 \le\prod_{|R|\ge2}\left(\frac{a_R}{\ph(a_R)}\right)^k.
\]
The elementary mean of $(n/\ph(n))^k$ on
$[A_R,(1+\eta)A_R)$ is bounded. On the multiples of $p$ its sum
is $O_k(A_R/p)$, uniformly as $A_R/p\to\infty$. Thus each of the two required divisibilities
gives a factor $O_k(1/p)$, whether its coordinate is a singleton
or not. Their contribution in a box is therefore
\[
 \ll_{k,\delta,\eta}\frac V{p^2(\log x)^k}.
\]
The boxes are disjoint and lie in $\prod_Sa_S\le(1+\eta)^Nx$.
Their total volume is $O_{k,\eta}(x(\log x)^{N-1})$, as follows by setting
$a_S=e^{u_S}$ and integrating according to $\sum_Su_S$.
Summing over $z<p\le x^{\delta/2}$ gives
$O_{k,\delta,\eta}(x(\log x)^{2^k-k-2}/z)$.

For $p>x^{\delta/2}$ discard all prime conditions. On
$\prod_Sa_S\le cx$, where $c=2^N$, use
$1\le cx/\prod_Sa_S$ and
\[
 \sum_{\substack{a\le cx\\p\mid a}}\frac1a
 \le\frac{1+\log(cx)}p.
\]
The resulting bound, summed over these primes, is
\[
 \ll_k x(\log x)^N\sum_{p>x^{\delta/2}}\frac1{p^2}
 \ll_k x^{1-\delta/2}(\log x)^N=o(x(\log x)^{2^k-k-2}).
\]
There are only finitely many incomparable pairs. Hence all the
coprimality conditions may be restored after first letting
$x\to\infty$ and then $z\to\infty$.

\subsection{The integral and the moments}

For $\mathbf t=(t_S)_{S\ne\varnothing}$ put
\[
 F(\mathbf t)=\prod_{i=1}^k
       \left(\sum_{i\in S}t_S\right)^{-1}.
\]
Let $I_k(\delta)$ be the integral of $F$ over
$t_S\ge\delta$, $\sum_St_S=1$, with $t_{[k]}$ eliminated and
measure $\prod_{S\ne[k]}\mathrm dt_S$.

Formula \eqref{eq:box-main}, summed over boxes contained in or
meeting the product restriction, bounds $P_{k,\delta}(x)$ between
the corresponding continuous integrals multiplied by $\mathfrak A_k(z)$,
with product bounds
$(1+\eta)^{-N}x$ and $(1+\eta)^Nx$, apart from the errors already
estimated. For any fixed $c>0$, the substitution $a_S=x^{t_S}$ gives
\[
 \begin{aligned}
 \int_{\substack{a_S\ge x^\delta\\\prod_Sa_S\le cx}}
   \frac{\prod_S\mathrm da_S}
        {\prod_i\log\left(\prod_{i\in S}a_S\right)}
 &=(\log x)^{N-k}
   \int_{\substack{t_S\ge\delta\\
            \sum_St_S\le1+\log c/\log x}}
       x^{\sum_St_S}F(\mathbf t)\,\prod_S\mathrm dt_S\\
 &\sim cx(\log x)^{N-k-1}I_k(\delta).
 \end{aligned}
\]
For the last asymptotic, fix $s=\sum_S t_S$ and integrate $F$
over the remaining coordinates. The resulting integral is bounded
and continuous near $s=1$, as is seen by putting
$t_S=\delta+(s-N\delta)y_S$ with $\sum_S y_S=1$ and $y_S\ge0$.
Set
$v=(1-s)\log x+\log c$ and apply dominated convergence with the
weight $e^{-v}$.

Let $x\to\infty$, then $z\to\infty$, and then $\eta\to0^+$.
We obtain
\begin{equation}\label{eq:interior-asymptotic}
 P_{k,\delta}(x)
 \sim\mathfrak A_k I_k(\delta)x(\log x)^{N-k-1}.
\end{equation}

\enlargethispage{\baselineskip}
We next prove the representation
\[
 \mathfrak J_k=
 \int_{\substack{t_S\ge0\\\sum_St_S\le1}}
                  F(\mathbf t)\,\prod_S\mathrm dt_S.
\]
The integral on the right is finite. Indeed, put $v=t_{[k]}$ and use
$\sum_{i\in S}t_S\ge t_{\{i\}}+v$. Enlarging the domain to the
unit cube bounds this integral by
\[
 \int_0^1\left(\log\frac{1+v}{v}\right)^k\,\mathrm dv<\infty.
\]
We have
\[
 \left(\sum_{i\in S}t_S\right)^{-1}
 =\int_0^\infty
       e^{-u_i\sum_{i\in S}t_S}\,\mathrm du_i.
\]
The integrands are nonnegative, so the order of integration may be
interchanged by the Fubini--Tonelli theorem
\cite[Theorem~2.37(a)]{Folland}.
Since $F$ is homogeneous of degree $-k$ in $N$ variables,
the substitution $t_S=ry_S$, with $r=\sum_S t_S$ and
$\sum_S y_S=1$, gives the radial factor $r^{N-k-1}\,\mathrm dr$.
As $\int_0^\infty e^{-r}r^{N-k-1}\,\mathrm dr
=(N-k)!\int_0^1r^{N-k-1}\,\mathrm dr$, radial integration followed
by this interchange gives
\[
 \begin{aligned}
 (N-k)!\int_{\substack{t_S\ge0\\\sum_St_S\le1}}
                  F(\mathbf t)\,\prod_S\mathrm dt_S
 &=\int_{[0,\infty)^N}e^{-\sum_St_S}F(\mathbf t)
                    \,\prod_S\mathrm dt_S\\
 &=\int_{[0,\infty)^k}
       \prod_{S\ne\varnothing}
       \left(1+\sum_{i\in S}u_i\right)^{-1}
       \,\mathrm du_1\cdots\mathrm du_k\\
 &=(N-k)!\mathfrak J_k.
 \end{aligned}
\]
The last equality is \eqref{eq:integral-factor}, since $N-k=2^k-k-1$.
This proves the representation and the convergence of that integral.
Radial integration and monotone convergence also give
\[
 I_k(\delta)\longrightarrow (N-k)\mathfrak J_k
 \qquad(\delta\to0^+).
\]

By Lemma~\ref{lem:boundary}, the count omitted in
\eqref{eq:interior-asymptotic}, divided by $x(\log x)^{N-k-1}$,
has upper limit $O_k(\sqrt\delta)$.
Letting $\delta\to0^+$ and using $C_k=\mathfrak A_k\mathfrak J_k$
now gives
\[
 P_k(x)\sim(2^k-k-1)C_kx(\log x)^{2^k-k-2},
\]
as required.

\section{The constants \texorpdfstring{$C_k$}{Ck} for \texorpdfstring{$k=2$ and $k=3$}{k=2 and k=3}}\label{sec:constants}

For $k=2$, summing the series in \eqref{eq:arithmetic-factor} gives
the factor
\[
 \frac{p^2-p+1}{p(p-1)}
 =\frac{1-p^{-6}}{(1-p^{-2})(1-p^{-3})},
 \qquad
 \mathfrak A_2=\frac{\zeta(2)\zeta(3)}{\zeta(6)}.
\]
By integrating first with respect to $u_2$ in
\eqref{eq:integral-factor}, we obtain
\[
 \mathfrak J_2
 =\int_0^\infty\frac{\log(1+u)}{u(1+u)}\,\mathrm du
 =\int_0^1\frac{-\log t}{1-t}\,\mathrm dt
 =\sum_{n\ge1}\frac1{n^2}=\zeta(2).
\]
Thus $C_2=\zeta(2)^2\zeta(3)/\zeta(6)$.

For $k=3$, the series in \eqref{eq:arithmetic-factor} similarly gives
\[
 \mathfrak A_3=\prod_{p}
 \biggl(1-\frac2{p^3}+\frac1{p^4}\biggr).
\]
Indeed, for $0<q<1$ and $b\in\mathbb R$, we expand $(v+b)^3$ and
differentiate the geometric series with respect to $q$ to obtain
\[
 \sum_{v\ge0}(v+b)^3q^v
 =\frac{b^3}{1-q}+\frac{3b^2q}{(1-q)^2}
  +\frac{3bq(1+q)}{(1-q)^3}+\frac{q(1+4q+q^2)}{(1-q)^4}.
\]
Taking $q=1/p$ and $b=(1-2q)/(1-q)$, we multiply by $(1-q)^5$
to obtain $1-2q^3+q^4$, as asserted.

It remains to evaluate $\mathfrak J_3$.
Write $I=24\mathfrak J_3$ and put $x=u_1$, $y=u_2$ and $w=1+u_3$ in
\eqref{eq:integral-factor}. Then
\[
 I=\int_0^\infty\!\int_0^\infty
 \left(\int_1^\infty\frac{\mathrm dw}{w(w+x)(w+y)(w+x+y)}\right)
 \frac{\mathrm dx\,\mathrm dy}{(1+x)(1+y)(1+x+y)}.
\]
By partial fractions, for $x,y>0$ with $x\ne y$, we have
\[
 \int_1^\infty\frac{\mathrm dw}{w(w+x)(w+y)(w+x+y)}
 =\frac1{xy}\left(\frac{\log(1+x+y)}{x+y}
              -\frac{\log(1+x)-\log(1+y)}{x-y}\right).
\]
The expression on the right extends continuously to $x=y>0$.
By symmetry we may integrate over $x>y$ and double the result. Put
\[
 t=\frac{x+y}{2+x+y},\qquad r=\frac{x-y}{x+y},\qquad
 f(t)=\frac12\log\frac{1+t}{1-t}.
\]
Then $0<t,r<1$, $x=t(1+r)/(1-t)$, $y=t(1-r)/(1-t)$, and
$\mathrm dx\,\mathrm dy=2t(1-t)^{-3}\,\mathrm dt\,\mathrm dr$. Substitution gives
\[
 \frac I4=\int_0^1\frac{(1-t)^2}{t^2(1+t)^2}H(t)\,\mathrm dt,
\]
where
\[
 H(t)=\int_0^1\left(f(t)-\frac{f(rt)}r\right)
 \left(\frac1{1-r^2}-\frac{t^2}{1-r^2t^2}\right)\,\mathrm dr.
\]
To evaluate $H(t)$, let $G(t)$ denote the contribution from $1/(1-r^2)$
in the last integral. Since $f'(t)=1/(1-t^2)$, we have
\[
 G'(t)=\int_0^1\frac{t^2\,\mathrm dr}{(1-t^2)(1-r^2t^2)}
       =\frac{t f(t)}{1-t^2}.
\]
The differentiated integrand is bounded for $0\le t\le b<1$, and $G(0)=0$.
In the other term put $v=rt$. It follows that
\begin{align*}
 H(t)&=\int_0^t\frac{vf(v)}{1-v^2}\,\mathrm dv-tf(t)^2
            +t^2\int_0^t\frac{f(v)}{v(1-v^2)}\,\mathrm dv\\
 &=\int_0^t \frac{(t-v)^2f(v)}{v(1-v^2)}\,\mathrm dv,
\end{align*}
where we used $f(t)^2=2\int_0^t f(v)/(1-v^2)\,\mathrm dv$.

We may now change the order of integration by nonnegativity. Since
\[
 \frac{(1-t)^2(t-v)^2}{t^2(1+t)^2}
 =1-\frac{2v(2v+1)}t+\frac{v^2}{t^2}
   +\frac{4(v^2-1)}{1+t}+\frac{4(v+1)^2}{(1+t)^2},
\]
integrating with respect to $t$ from $v$ to $1$ gives
\[
 \frac I4=\int_0^1 f(v)\left(\frac{3+4\log((1+v)/2)}v+
                 \log v\left(\frac{3}{1-v}-\frac1{1+v}\right)\right)\,\mathrm dv.
\]

All the integrals below converge absolutely. Put $L=\log 2$ and write
\[
 A=\int_0^1\frac{\log^2(1+v)}v\,\mathrm dv,\quad
 B=\int_0^1\frac{\log(1+v)\log(1-v)}v\,\mathrm dv,\quad
 D=\int_0^1\frac{f(v)^2}v\,\mathrm dv .
\]
Expanding $1/(1-u)$ and $1/(1-u^2)$ in geometric series, we get
\[
 \int_0^1\frac{\log^2(1-v)}v\,\mathrm dv=2\zeta(3),\qquad
 D=\frac12\int_0^1\frac{\log^2 u}{1-u^2}\,\mathrm du=\frac78\zeta(3),
\]
where we have put $u=1-v$ in the first integral and $u=(1-v)/(1+v)$ in the second.
Since $\int_0^1\log^2(1-v^2)\,\mathrm dv/v=\zeta(3)$, we obtain
\[
 A+2B=-\zeta(3),\qquad A-2B=\frac32\zeta(3)
\]
by expanding $\log^2(1-v^2)$ and $4f(v)^2$ and integrating with
respect to $\mathrm dv/v$. Hence
$A=\zeta(3)/4$ and $B=-5\zeta(3)/8$. In particular, 
\begin{align*}
 \int_0^1\frac{f(v)}v\,\mathrm dv&=\sum_{j\ge0}\frac1{(2j+1)^2}=\frac34\zeta(2),\\
\qquad
\int_0^1\frac{f(v)\log(1+v)}v\,\mathrm dv&=\frac{A-B}2=\frac7{16}\zeta(3).
\end{align*}

It remains to evaluate the terms involving $\log v$. Put
$\mathcal R(a)=\int_0^a\log(1+s)\,\mathrm ds/s$. Writing
$\log(1+v)=\int_0^1 v\,\mathrm da/(1+av)$ and using
\[
 \frac{v}{(1-v)(1+av)}=\frac1{1+a}\left(\frac1{1-v}-\frac1{1+av}\right),
\]
we have
\begin{align*}
 \int_0^1\frac{\log v\log(1+v)}{1-v}\,\mathrm dv
 &=-L\zeta(2)+\int_0^1\frac{\mathcal R(a)}{a(1+a)}\,\mathrm da\\
 &=-L\zeta(2)+\frac34\zeta(3)-L \mathcal R(1)+A
   =\zeta(3)-\frac32 L\zeta(2).
\end{align*}
Indeed, $\int_0^1\log v\,\mathrm dv/(1+av)=-\mathcal R(a)/a$ by parts for $a>0$.
The series for $\mathcal R(a)$ gives $\mathcal R(1)=\zeta(2)/2$ and
$\int_0^1 \mathcal R(a)\,\mathrm da/a=3\zeta(3)/4$, while
$\int_0^1\mathcal R(a)\,\mathrm da/(1+a)=L\mathcal R(1)-A$ by parts.
Integration by parts gives $\int_0^1\log v\log(1-v)\,\mathrm dv/(1-v)=\zeta(3)$. We therefore obtain
\begin{align*}
 \int_0^1 f(v)\log v\left(\frac3{1-v}-\frac1{1+v}\right)\,\mathrm dv
 &=4\int_0^1\frac{f(v)\log v}{1-v}\,\mathrm dv
      -\int_0^1\log v\,\mathrm d(f(v)^2)\\
 &=-3L\zeta(2)+D.
\end{align*}
Combining these identities yields
\[
 \frac I4=\left(\frac94-6L\right)\zeta(2)+\frac{21}8\zeta(3).
\]
Since $I=24\mathfrak J_3$, we obtain
\[
 \mathfrak J_3=\left(\frac38-\log 2\right)\zeta(2)+\frac7{16}\zeta(3).
\]
Together with \eqref{eq:constant} and the above evaluation of
$\mathfrak A_3$, this proves the formula for $C_3$ stated after
Theorem~\ref{thm:main}.

For the numerical evaluation, we may write
\[
 \mathfrak A_3=\frac{\zeta(4)}{\zeta(3)^2}
       \prod_p\left(1-\frac{1}{p^2(p^2+p+1)^2}\right).
\]
For an integer $X\ge2$, the product over $p>X$ differs from $1$ by at
most $\sum_{n>X} n^{-6}\le 1/(5X^5)$. Taking $X=10^5$, we obtain
\begin{align*}
\mathfrak J_3&=0.002568759557554656\ldots,\\
C_3&=0.001912943677714134\ldots\,.
\end{align*}

\section*{AI disclosure}
The authors suggested expanding the congruence conditions using
Dirichlet characters and identifying part of the resulting sums as
the main term. Following this suggestion, OpenAI's ChatGPT~6 obtained
an initial proof for the second moment under the Elliott--Halberstam
conjecture. Further discussion showed that character sums were
unnecessary, and ChatGPT developed a direct proof using finite divisor
sums. The authors then reorganized that argument following the proof
structure of Ding, Guo and Zhang \cite{DGZ}. The authors subsequently
suggested considering higher moments in conjunction with Gabdullin's
work. After discussions, ChatGPT~6 worked out the
asymptotic formulae for all fixed integral moments of order $k\ge2$
under the Elliott--Halberstam conjecture, with explicit leading constants.
ChatGPT also supplied the proof of the formula for $\mathfrak J_3$ in
Section~\ref{sec:constants} which was first discovered by the authors using Mathematica. The authors have revised and rewritten the manuscript.
The authors take responsibility for the contents of the manuscript.


\begin{thebibliography}{99}

\bibitem{Ding}
Y.~Ding, On a conjecture of M.~R.~Murty and V.~K.~Murty,
\emph{Canad. Math. Bull.} \textbf{66} (2023), no.~2, 679--681.

\bibitem{DGZ}
Y.~Ding, V.~Z.~Guo and Y.~Zhang,
On a conjecture of M.~R.~Murty and V.~K.~Murty II,
preprint, \href{https://arxiv.org/abs/2209.01087v2}{arXiv:2209.01087v2}, 2023.

\bibitem{EH}
P.~D.~T.~A.~Elliott and H.~Halberstam,
A conjecture in prime number theory,
\emph{Symposia Mathematica}, vol.~IV (INDAM, Rome, 1968/69),
Academic Press, London, 1970, pp.~59--72.

\bibitem{Erdos}
P.~Erd\H{o}s, \"Uber die Anzahl der L\"osungen von $[p-1,q-1]\le x$
(Aus einem Brief von P.~Erd\H{o}s an K.~Prachar),
\emph{Monatsh. Math.} \textbf{59} (1955), 318--319.

\bibitem{Fan}
K.~S.~Fan, The shifted prime-divisor function over shifted primes,
\emph{Ramanujan J.} \textbf{66} (2025), Paper No.~44, 46~pp.


\bibitem{FanPollack}
K.~S.~Fan and P.~Pollack,
The maximal order of the shifted-prime divisor function,
\emph{Integers} \textbf{26A} (2026), Paper No.~A9, 14~pp.


\bibitem{FP}
K.~S.~Fan and C.~Pomerance, Shifted-prime divisors,
preprint, \href{https://arxiv.org/abs/2401.10427}{arXiv:2401.10427}, 2024,
to appear in \emph{Essays in Analytic Number Theory: In Honor of
Helmut Maier's 70th Birthday}, Springer.

\bibitem{Folland}
G.~B.~Folland, \emph{Real Analysis: Modern Techniques and Their Applications},
2nd ed., John Wiley \& Sons, New York, 1999.

\bibitem{Gabdullin}
M.~R.~Gabdullin, Moments of the shifted prime divisor function,
preprint, \href{https://arxiv.org/abs/2505.24050}{arXiv:2505.24050}, 2025.

\bibitem{MM}
M.~R.~Murty and V.~K.~Murty,
A variant of the Hardy--Ramanujan theorem,
\emph{Hardy--Ramanujan J.} \textbf{44} (2021), 32--40.


\bibitem{Pollack}
P.~Pollack, Nonnegative multiplicative functions on sifted sets,
and the square roots of $-1$ modulo shifted primes,
\emph{Glasgow Math. J.} \textbf{62} (2020), no.~1, 187--199.


\bibitem{Prachar}
K.~Prachar, \"Uber die Anzahl der Teiler einer nat\"urlichen Zahl,
welche die Form $p-1$ haben,
\emph{Monatsh. Math.} \textbf{59} (1955), 91--97.


\end{thebibliography}
\end{document}